\documentclass[11pt]{amsart}
\usepackage[a4paper,margin=2.6cm]{geometry}
\usepackage{amssymb,amsmath}
\usepackage[T1]{fontenc}
\usepackage{lmodern}
\usepackage{xcolor}
\usepackage{tikz}
\usetikzlibrary{arrows.meta,calc,positioning}
\usepackage{booktabs}
\usepackage[colorlinks=true,linkcolor=blue!50!black,citecolor=blue!50!black,urlcolor=blue!50!black]{hyperref}

\newtheorem{theorem}{Theorem}[section]
\newtheorem{proposition}[theorem]{Proposition}
\newtheorem{lemma}[theorem]{Lemma}
\newtheorem{corollary}[theorem]{Corollary}
\theoremstyle{remark}
\newtheorem{example}[theorem]{Example}

\newcommand{\Z}{\mathbb{Z}}
\newcommand{\F}{\mathbb{F}}

\DeclareMathOperator{\Stab}{Stab}
\DeclareMathOperator{\Cay}{Cay}
\newcommand{\Wall}{W_{\mathrm{all}}}
\newcommand{\dlin}{d_{\mathrm{lin}}}

\begin{document}

\title{Rigidity and complexity of signed states in minimum abelian Cayley hosts}

\author{Rigobert Fokam Souop}
\author{Laurent Bitjoka}

\thanks{R.~Fokam Souop (corresponding author): Laboratory of Energy, Signal, Imaging and Automation (LESIA), University of Ngaound\'er\'e, P.O. Box 454, Ngaound\'er\'e, Cameroon. Email: \texttt{fokamrigobert@gmail.com}.}
\thanks{L.~Bitjoka: Laboratory of Energy, Signal, Imaging and Automation (LESIA), University of Ngaound\'er\'e, P.O. Box 454, Ngaound\'er\'e, Cameroon, and Laboratory of Scientific Artificial Intelligence and Applied Mathematics, University of Garoua, P.O. Box 346, Garoua, Cameroon. Email: \texttt{laurent.bitjoka@univ-garoua.cm}.}
\date{December 2026}

\begin{abstract}
We rank induced embeddings of a graph into abelian Cayley graphs $\Cay(A,S)$ by the pair $(|A|,|S|)$. Once $|A|$ is minimum, $|S|$ is governed by which edge gains coincide.
A signed state prescribes equalities between edge gains, up to sign, together with declared involutions. A state compatible with a larger host can have no realization at the minimum order.
For blow-ups of vertex-deleted regular graphs, equality in the Erd\H{o}s--Kelly bound determines the entire host and, when the base has no open twins, identifies its fibres as cosets of the stabilizer of the connection set. On a path blow-up $P_r[q]$, this gives an exact fibre-group criterion for realization at order $(r+1)q$. The resulting problem is polynomial-time for $q=2$ and NP-complete for every fixed $q\ge 3$, even when positive merges preserve a supplied larger-host witness. We characterize forced single-pair collisions and give a parameterized algorithm for every fixed fibre size, with a sharper bound for prime fibres. Exact ternary examples and a sampling experiment show that a state can be infeasible even when no single pair is forced to collide.
\end{abstract}

\maketitle

\section{Introduction}

Let $G$ be a finite connected simple graph. We seek an injective map $f\colon V(G)\to A$ into a finite abelian group and a symmetric set $S\subseteq A\setminus\{0\}$ such that
\begin{equation}\label{eq:induced}
uv\in E(G)\iff f(v)-f(u)\in S\qquad (u\ne v).
\end{equation}
We compare hosts by the pair $(|A|,|S|)$, ordered lexicographically, and write $\eta(G)$ for the least possible order.

A common way to search for a small host is to identify edge gains. For example, equating opposite gains on a four-cycle makes it a parallelogram and can reduce the free rank of the group presentation. The chosen equalities can hold in a known host and still exclude every host of order $\eta(G)$. The decision problem in this paper starts with those equalities, encoded as a signed state, and asks whether the minimum order is still possible.
In the blow-up $P_r[q]$, each of the $r$ path vertices is replaced by an independent fibre of size $q$, and consecutive fibres are joined completely.

\noindent\emph{Why signed states.}
Under the lexicographic order, once $|A|=\eta(G)$ is reached, the remaining objective is $|S|$. For a given labelling, the smallest admissible connection set consists of the edge gains and their negatives (Section~\ref{sec:signed}), so $|S|$ is controlled by which edges share a gain up to sign: a state with $\kappa$ classes, $|I|$ of them declared involutive, has realizations of degree at most $2\kappa-|I|$. Conversely, every host of order $\eta(G)$ determines such a state, namely the partition of the edges by equal gains up to sign with the involutive gains declared, and the connection set $D_E(f)$ of its labelling then has exactly $2\kappa-|I|$ elements. Hence $G$ has a host of order $\eta(G)$ and degree at most $s$ if and only if some state with $2\kappa-|I|\le s$ is realizable at that order. Deciding whether a prescribed pattern of coincidences survives at order $\eta(G)$ is therefore the elementary step in minimizing the second coordinate of the host order.

A signed state is a gain-graph constraint in the sense of Zaslavsky~\cite{Zaslavsky} and of voltage assignments~\cite{GrossTucker}, except that the gain group is not fixed in advance: the gains are unknown elements of an abelian group of prescribed order, subject to balance along cycles. On the rigid hosts of Theorem~\ref{thm:rigidity}, once a fibre group is fixed, realizability at the minimum order becomes a constraint satisfaction problem over a finite abelian group in which linear gain equations are combined with the disequalities that express injectivity (Proposition~\ref{prop:fibreeq}). Systems of linear equations over a fixed finite abelian group, and more generally constraints of bounded arity that are cosets of subgroups of powers of a fixed finite group, are solvable in polynomial time~\cite{GoldmannRussell,FederVardi}, whereas the simultaneous nonvanishing of linear forms is the setting of Alon and Tarsi~\cite{AlonTarsi} and of group connectivity~\cite{JaegerEtAl}. Theorem~\ref{thm:complexity} locates the threshold between these two regimes for the incidence patterns of path blow-ups. The unrestricted question of deciding $\eta(G)\le N$ is the case of the root state for arbitrary $G$ and $N$; we do not know its complexity (Section~\ref{sec:conclusion}).

\subsection{Contributions}
\begin{enumerate}
\item For a blow-up of a vertex-deleted regular graph, equality in the cut bound forces the whole regular completion. If the completed base has no open twins, the abelian Cayley hosts at equality have coset fibres (Theorem~\ref{thm:rigidity}). For $P_r[q]$ this gives an exact reduction to gain equations and injectivity constraints on a group of order $q$ (Theorem~\ref{thm:split}).
\item Minimum-order feasibility of a signed state on $P_r[q]$ is polynomial-time for $q=2$ and NP-complete for every fixed $q\ge3$. The hardness already holds for positive gain identifications that preserve a supplied larger-host witness (Theorem~\ref{thm:complexity}). The reduction is short once Theorem~\ref{thm:split} is available; its content lies in these two restrictions, under which each merge taken alone is harmless (Proposition~\ref{prop:singlemerge}) and a realization at a larger order is known.
\item We characterize forced single-pair collisions and reduce feasibility over all abelian fibre types to a search on the subgroup generated by within-fibre differences modulo $q$ (Lemma~\ref{lem:pair} and Theorem~\ref{thm:dq}). The prime-field bound in Theorem~\ref{thm:prime} is sharper. Table~\ref{tab:sample} measures how often the single-pair test detects an exclusion in sampled ternary states.
\end{enumerate}

Section~\ref{sec:signed} introduces signed states and the lattice certificates used later. Section~\ref{sec:rigidity} proves the rigidity theorem and the multipartite square criterion. Section~\ref{sec:states} gives the split-host criterion on path blow-ups, the complexity classification, the exclusion certificates and the parameterized algorithms. Section~\ref{sec:experiment} reports the sampling experiment, and Section~\ref{sec:conclusion} discusses the scope of the results and open questions.

\subsection{Related work and companion results}
Babai and S\'os~\cite{BabaiSos} use Sidon sets for induced Cayley embeddings. Bose's construction~\cite{Bose}, also the $B_2$ case of the Bose--Chowla construction~\cite{BoseChowla}, gives a Sidon set of size $p$ in $\Z_{p^2-1}$ for each prime power $p$. Godsil and Imrich~\cite{GodsilImrich} study induced embeddings for prescribed sufficiently large groups. Representation modulo $n$ fixes the ambient group to be cyclic and the connection set to be its units~\cite{ErdosEvans,EvansIsaakNarayan}. Minimal Cayley graphs, whose generating sets are inclusion-minimal, are studied with respect to the graphs they contain by Knauer and Soto G\'omez~\cite{KnauerSoto} and with respect to their chromatic number by Garc\'ia-Marco and Knauer~\cite{GarciaMarcoKnauer}. For abelian Cayley graphs, Potechin and Tsang~\cite{PotechinTsang} bound from below the maximum degree of every induced subgraph on more than half of the vertices, and Lehner and Verret~\cite{LehnerVerret} showed that the analogous bound fails for Cayley graphs in general. Fox, Sauermann and Wei~\cite{FoxSauermannWei} show that when a graph is obtained from a random abelian Cayley graph by deleting a few vertices, almost surely the graphs with the most induced copies of it are balanced iterated blow-ups of the Cayley graph; vertex-deleted Cayley graphs and their blow-ups are also the objects of Theorem~\ref{thm:rigidity}, here with the host order as the objective. We minimize the order of an abelian Cayley host containing a specified graph as an induced subgraph.

Erd\H{o}s and Kelly~\cite{ErdosKelly} study the order of induced regular completions. Akiyama, Era and Harary~\cite{AkiyamaEraHarary} treat the related containment problem that permits additional edges on the original vertices. Gain-graph balance and voltage assignments give the underlying formalism for edge labels and closed-walk relations~\cite{Zaslavsky,GrossTucker}. A signed state shares gain variables across edge classes and may also require specified gains to be involutions.

The signed presentation and the cycle lattice used in Section~\ref{sec:signed} are introduced in~\cite{FB-induced}. The independent-complement observation at equality and a standard commuting-square argument are used in~\cite{FB-degree}. The minimum orders for complete multipartite graphs and path blow-ups follow from~\cite[Theorems~5.1 and~5.2]{FB-hosts}. The completion and coset classification in Theorem~\ref{thm:rigidity}, the minimum-host square criterion in Theorem~\ref{thm:square}, and the feasibility and algorithmic results in Section~\ref{sec:states} concern the structure and constraints at those orders. The proofs below use the statements and definitions given here.

\section{Signed presentations and certificates}\label{sec:signed}

We assume $|V(G)|\ge2$. Fix a vertex order and orient each edge from its smaller endpoint to its larger endpoint. A signed state $P$ consists of a partition of the edges into $\kappa$ nonempty classes, a sign $\sigma_e\in\{1,-1\}$ for each oriented edge, and a set $I\subseteq\{1,\dots,\kappa\}$ of declared involution classes. If $c(e)$ is the class of $e=(u,v)$, the state requires
\begin{equation}\label{eq:state}
f(v)-f(u)=\sigma_e g_{c(e)},\qquad 2g_c=0\quad (c\in I).
\end{equation}
A realization of $P$ satisfies \eqref{eq:induced} and \eqref{eq:state}. Different classes can have the same gain up to sign, and a gain outside $I$ can have order two. Using only the required gains in a connection set gives degree at most $2\kappa-|I|$. If the $\kappa$ classes have distinct gains up to sign, the degree is $2\kappa-j$, where $j$ of their gains are involutions. Repeated gains up to sign reduce the number of required elements.

For a labelling $f$, put
\[
D_E(f)=\{\pm(f(v)-f(u)) : (u,v)\text{ is an oriented edge}\}.
\]
If $f$ is injective and no nonedge difference belongs to $D_E(f)$, then $S=D_E(f)$ is the smallest connection set for that labelling. We take this choice when computing the degree of a witness. The root state has one class per edge and no declared involutions. Its realizations impose no conditions beyond inducedness.

\subsection{The universal abelian group}
The spanning-tree calculation is the usual balance calculation for gain graphs~\cite{Zaslavsky}. Group-valued edge labels and their sums along walks also occur in voltage constructions for graph coverings~\cite{GrossTucker}. Here the gains are variables shared by classes, and the presentation imposes both cycle balance and the declared involutions.

Let $e_1,\dots,e_\kappa$ be the standard basis of $\Z^\kappa$. Choose a root vertex $v_0$ and a spanning tree. Put $p_{v_0}=0$. For each vertex $v$, define $p_v$ by summing $\sigma_e e_{c(e)}$ along the tree path from $v_0$ to $v$, changing the sign for a backwards traversal. Let $M_P$ be the matrix consisting of the rows
\[
p_v-p_u-\sigma_e e_{c(e)}\quad (e=(u,v)),\qquad 2e_c\quad (c\in I).
\]
Write $\Lambda_P$ for its integer row lattice and $U_P=\Z^\kappa/\Lambda_P$. The free rank $\rho(P)$ is the rank of the free abelian part of $U_P$. The forbidden vectors form the set
\begin{equation}\label{eq:forbidden}
\begin{aligned}
F_P={}&\{p_v-p_u : u<v\}\\
&\cup\{p_v-p_u-\epsilon e_c : uv\notin E(G),\ u<v,\ 1\le c\le\kappa,\ \epsilon\in\{1,-1\}\}.
\end{aligned}
\end{equation}
In the first line it is immaterial which orientation is used. In the second line both signs of the gain are included.

\begin{proposition}[Realizations and quotients]\label{prop:quotients}
Fix a finite abelian group $A$. After normalizing $f(v_0)=0$ and taking $S=D_E(f)$, realizations of $P$ in $A$ correspond to homomorphisms $U_P\to A$ whose composites with $\Z^\kappa\to U_P$ send every vector in $F_P$ to a nonzero element. A realization generates $A$ by its edge differences exactly when the homomorphism is surjective.

In particular, $P$ has a realization in some finite abelian group if and only if $F_P\cap\Lambda_P=\emptyset$. Its generating realizations of order $N$, up to isomorphism of the host with the labels transported, correspond to lattices $L$ satisfying
\[
\Lambda_P\subseteq L\subseteq\Z^\kappa,\qquad [\Z^\kappa:L]=N,\qquad L\cap F_P=\emptyset.
\]
\end{proposition}

\begin{proof}
In a realization the translated label of $v$ is the image of $p_v$ under the map $e_c\mapsto g_c$. This map kills the rows of $M_P$, and the conditions in \eqref{eq:forbidden} are precisely injectivity and separation of edge and nonedge differences. Conversely, a homomorphism satisfying these conditions gives the labels and connection set just described. Every class occurs on an edge, so its image generates the same subgroup as the edge differences.

Any vector in $F_P\cap\Lambda_P$ vanishes in every quotient. For the converse, write $U_P\cong K\oplus\Z^t$ with $K$ finite and suppose every forbidden image is nonzero. Keep $K$ and reduce the free coordinates modulo an integer greater than all absolute coordinate values of the forbidden images, and at least two. A free coordinate that was nonzero stays nonzero after reduction, and $K$ is unchanged. Thus the resulting finite quotient separates all forbidden images. Finally, a surjective map out of $\Z^\kappa$ has kernel $L$ and identifies its target with $\Z^\kappa/L$. This gives the claimed correspondence.
\end{proof}

\subsection{Exact index and ambient order}
A generating realization at order $N$ has exact index $N$ in the presentation. Ambient realizability at order $N$ also allows an image inside a proper subgroup. Throughout, an all-group exclusion at order $N$ means ambient exclusion in every abelian group of that order.

\begin{proposition}[Divisor criterion]\label{prop:divisor}
Let $n=|V(G)|$. A state $P$ has an ambient realization in some abelian group of order $N$ if and only if it has a generating realization at some divisor $\nu\mid N$, $\nu\ge n$.
\end{proposition}

\begin{proof}
In an ambient realization the translated labels lie in the subgroup generated by the edge differences, because $G$ is connected. Using only the required generators gives a generating realization in that subgroup. Its order divides $N$ and is at least $n$. Conversely, embed a group of order $\nu$ as the first factor of its direct product with $\Z_{N/\nu}$. The labels and connection set in that factor still induce $G$ and satisfy the state.
\end{proof}

For example, the labels $0,2,4,6$ with connection set $\{\pm2\}$ realize $P_4$ in $\Z_{10}$, with the image lying in the subgroup of order five. An exact-index exclusion at an order $N<2n$ therefore suffices for ambient exclusion at $N$, since every proper divisor is smaller than $n$. At larger orders the applicable divisors must also be covered, unless an independent ambient certificate gives the exclusion directly. For exclusion in a named group, any subgroup used in a lifting argument must belong to that group.
At the least ambient order of a state, every realization generates the ambient group by its edge differences, since otherwise Proposition~\ref{prop:divisor} gives a realization at a smaller order.

\subsection{Exclusion by an integer certificate}

\begin{lemma}[Forced forbidden vectors]\label{lem:forced}
Let $A$ be a finite abelian group of exponent $b$. A vector $w\in\Z^\kappa$ vanishes under every homomorphism $U_P\to A$ if and only if
\begin{equation}\label{eq:forced}
w\in\Lambda_P+b\Z^\kappa.
\end{equation}
If $w\in F_P$ satisfies \eqref{eq:forced}, no realization of $P$ exists in $A$. A certificate with $b=N$ gives an all-group exclusion at order $N$.
\end{lemma}

\begin{proof}
The implication from \eqref{eq:forced} follows because $bA=0$ and each relation row vanishes. Conversely, a finite abelian group of exponent $b$ contains a cyclic subgroup of order $b$. It suffices to separate a nonzero image of $w$ in $U_P/bU_P$ by a map to $\Z_b$. Decompose $U_P/bU_P$ into cyclic factors of orders $b_0\mid b$. A nonzero coordinate in $\Z_{b_0}$ is separated by projecting to that factor and embedding it into $\Z_b$ via multiplication by $b/b_0$. The final assertion uses the fact that the exponent of every group of order $N$ divides $N$.
\end{proof}

The integer identity $w=\lambda M_P+bz$ is checked directly. In the coordinates of the Smith normal form~\cite{KannanBachem,Stanley}, if a constrained coordinate has modulus $s_i$, its test is divisibility by $\gcd(s_i,b)$, and a free coordinate is tested for divisibility by $b$. Lemma~\ref{lem:forced} concerns identities true under all homomorphisms. Failure to find a forced forbidden vector leaves realizability unresolved, since different homomorphisms may violate different forbidden tests.

More generally, if $\sum_v a_v=0$ and $\sum_v a_vp_v\in\Lambda_P$, every realization satisfies $\sum_v a_vf(v)=0$. To use such an identity as a negative certificate, one checks the integer combination and the graph incidences and hypotheses of the structural theorem to which it is applied.

\subsection{Coarsenings and the vertex presentation}\label{sec:vertexpres}
A coarsening $P\to C$ adds signed gain equalities or involution declarations; we then call $C$ a child of $P$. A signed merge identifies two classes with a relative sign. Every realization of $C$ is a realization of $P$, so an exclusion of $P$ in a given group, or at a given ambient order, also excludes $C$. The converse fails: Example~\ref{ex:validmove} gives a child that loses the minimum order of its parent.

Fix a vertex $v_0$, put $x_{v_0}=0$, and let $x_v$, $v\ne v_0$, be the generators of a free abelian group of rank $n-1$. Write $d_e=x_v-x_u$ for an oriented edge $e=(u,v)$. In these coordinates the integer relation lattice $L_P$ of a signed state $P$ is generated by
\[
d_e-\sigma_e\sigma_{e_c}d_{e_c}\quad (c(e)=c),\qquad 2d_{e_c}\quad (c\in I),
\]
where $e_c$ is a representative of class $c$. Indeed, adjoining the $g_c$ with relations $d_e=\sigma_eg_{c(e)}$ gives a common presentation. Eliminating the gains using the representatives gives $\Z^{n-1}/L_P$. Eliminating the vertex generators along a spanning tree gives $U_P$. Thus, if $R_P$ is the rational span of $L_P$, the free rank of $P$ is $n-1-\dim R_P$.

\section{Rigidity at the cut bound}\label{sec:rigidity}

For a graph $X$ and integer $q\ge1$, let $X[q]$ denote the blow-up obtained by replacing each vertex by an independent set of size $q$, called its fibre, and each edge by a complete join. We call a graph open-twin-free if different vertices have different open neighbourhoods.

\begin{theorem}[Rigidity for blow-ups of vertex-deleted regular graphs]\label{thm:rigidity}
Let $Y$ be a finite connected $k$-regular graph with $k\ge1$, let $x\in V(Y)$, and let $X=Y-x$. Assume that $X$ is connected and has maximum degree $k$. Write $n_Y=|V(Y)|$. Every regular graph containing $X[q]$ induced has order at least $n_Yq$. At equality its degree is $kq$, and the embedded copy extends to $Y[q]$ by adjoining the whole complement as the fibre of $x$.

Suppose in addition that $Y$ is open-twin-free. Then $\eta(X[q])=n_Yq$ if and only if $Y$ is an abelian Cayley graph. In every abelian Cayley host of order $n_Yq$, the fibres of the completed copy are the full cosets of the order-$q$ subgroup $\Stab_A(S)$, and the quotient Cayley graph on these cosets is $Y$.
\end{theorem}

\begin{proof}
The copy contains $n=(n_Y-1)q$ vertices and $e=k(n_Y-2)q^2/2$ edges. Its maximum degree is $kq$, so a regular host of degree $d$ has $d\ge kq$. For $N$ the host order, the Erd\H{o}s--Kelly cut count~\cite{ErdosKelly} gives
\[
dn-2e\le d(N-n),\qquad N\ge 2(n_Y-1)q-\frac{k(n_Y-2)q^2}{d}\ge n_Yq.
\]
Since $\Delta(X)=k\ge1$, the copy has an edge. Hence $n_Y\ge3$ and $k(n_Y-2)q^2>0$, so the last inequality is strict whenever $d>kq$. Thus the last inequality is an equality only if $d=kq$. Equality in the cut inequality forces an independent complement of size $q$. A vertex whose base vertex is adjacent to $x$ has degree $(k-1)q$ within the copy and hence is adjacent to every exterior vertex. A vertex above a non-neighbour of $x$ already has degree $kq$ in the copy and has no exterior neighbours. These incidences complete $Y[q]$.

In $Y[q]$ we have $N_{Y[q]}((y,i))=N_Y(y)\times\{1,\dots,q\}$. As $Y$ is open-twin-free, the open-neighbourhood classes are exactly the fibres. In a Cayley graph $x'+S=y'+S$ holds exactly when $x'-y'\in H=\Stab_A(S)$. Hence the fibres are $H$-cosets and $|H|=q$. The set $S$ is a union of full $H$-cosets disjoint from $H$, so the quotient by $H$ is an abelian Cayley representation of $Y$. Conversely, from $Y=\Cay(B,T_B)$ and any abelian $H$ of order $q$, the product host $\Cay(B\times H,T_B\times H)$ realizes $Y[q]$ and contains the required induced copy.
\end{proof}

\begin{figure}[t]
\centering
\begin{tikzpicture}[x=1cm,y=1cm,
  fib/.style={draw=blue!45!black,fill=blue!6,rounded corners=2.5pt,minimum width=1.75cm,minimum height=0.9cm,font=\small},
  omit/.style={draw=blue!45!black,dashed,rounded corners=2.5pt,minimum width=1.75cm,minimum height=0.9cm,font=\small}]
\node[fib] (a) at (0,0) {$H$};
\node[fib] (b) at (2.6,0) {$s+H$};
\node[fib] (c) at (5.2,0) {$2s+H$};
\node[fib] (d) at (7.8,0) {$3s+H$};
\node[omit] (e) at (10.4,0) {$4s+H$};
\draw[blue!45!black,thick] (a)--(b) (b)--(c) (c)--(d);
\draw[blue!45!black,thick,dashed] (d)--(e);
\draw[blue!45!black,thick,dashed] (a.north) .. controls (3,1.7) and (7.4,1.7) .. (e.north);
\foreach \n/\l in {a/F_0,b/F_1,c/F_2,d/F_3}{\node[below=1pt of \n,font=\small] {$\l$};}
\node[below=1pt of e,font=\small\sffamily] {omitted fibre};
\end{tikzpicture}
\caption{The four full fibre cosets of $P_4[q]$ in a minimum host $C_5[q]$, with $q$ vertices per coset. A line between cosets denotes a complete join. Dashed lines involve the omitted coset $4s+H$.}
\label{fig:cosets}
\end{figure}
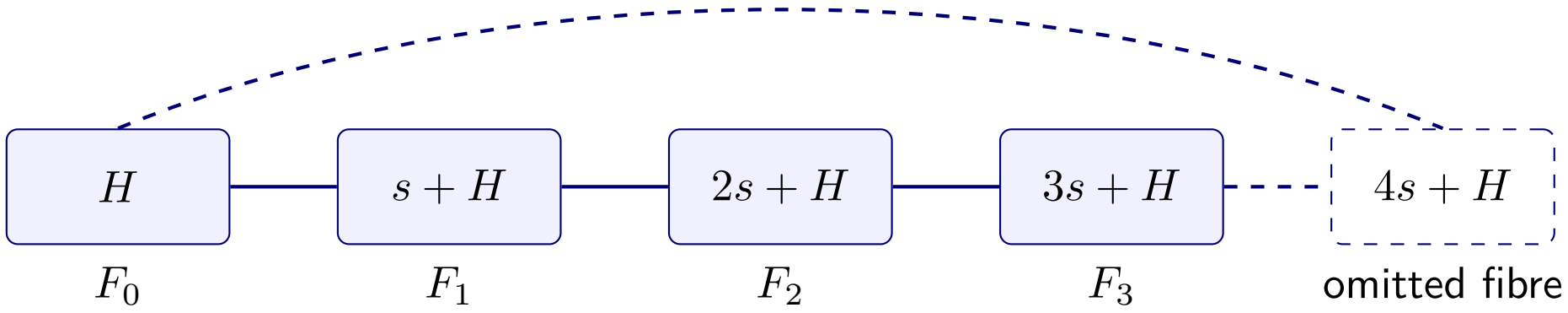

The independent-complement observation is also used in~\cite{FB-degree}. In the present setting the degrees of the vertices above neighbours and non-neighbours of $x$ determine the entire completion. Connectedness of $X$ keeps the input within our connected signed-state framework.

\begin{corollary}[Two consequences of equality rigidity]\label{cor:consequences}
For the $t$-dimensional hypercube $Q_t$ with $t\ge3$, and any vertex $x$, the minimum abelian Cayley host order of $(Q_t-x)[q]$ is $2^tq$. Every minimum host is $Q_t[q]$ of degree $tq$.

If $Y$ satisfies the hypotheses of Theorem~\ref{thm:rigidity}, is open-twin-free, has degree $k\ge3$, and contains no four-cycle, then $\eta((Y-x)[q])>q|V(Y)|$.
\end{corollary}

\begin{proof}
Use the representation of $Q_t$ on $\F_2^t$ by the coordinate unit vectors, and translate $x$ to zero. Each nonzero vertex can reach the all-ones vector by adding ones to its support, so deletion preserves connectedness. A vertex of weight at least two retains degree $t$. If translation by a nonzero vector stabilized the set of unit vectors, that vector would be the sum of two distinct unit vectors. Adding it to a third unit vector gives weight three, a contradiction. Thus $Q_t$ is open-twin-free. The first assertion follows. For the second assertion, use the standard observation that every abelian Cayley graph of degree at least three contains a four-cycle. A symmetric connection set of size at least three contains elements $a,b$ with $b\ne a,-a$, and $0,a,a+b,b$ are four distinct vertices of a four-cycle. Hence $Y$ has no abelian Cayley representation, and equality is impossible.
\end{proof}

For example, let $Y$ be the Petersen graph, whose vertices are the two-subsets of $\{1,\dots,5\}$, adjacent when disjoint. It is cubic, and two distinct vertices have at most one common neighbour, so it has no four-cycle or open twins. By symmetry take $x=\{4,5\}$. In $Y-x$, the six vertices meeting $x$ in one element form a cycle and retain degree three. Each of the other three vertices has two neighbours on the cycle. Thus $\eta((Y-x)[q])>10q$ for every $q\ge1$.

\subsection{Path blow-ups}
For $r\ge4$, apply Theorem~\ref{thm:rigidity} to $Y=C_{r+1}$ and $X=P_r$. The following form will be used in the signed-state problem.

\begin{corollary}[Minimum path-blow-up hosts]\label{cor:pathhosts}
Let $r\ge4$ and $q\ge2$. The minimum abelian Cayley host order of $P_r[q]$ is $T=(r+1)q$. Every regular host at this order is $C_{r+1}[q]$ of degree $2q$. In a minimum abelian Cayley host $\Cay(A,S)$, write $H=\Stab_A(S)$. There is an $s\in A$ whose image generates $A/H\cong\Z_{r+1}$, such that $S=(s+H)\cup(-s+H)$. After translation and change of sign of $s$ if required, the embedded fibres $F_0,\dots,F_{r-1}$ are the cosets $is+H$.
\end{corollary}

\begin{proof}
The cycle of length at least five is open-twin-free and is Cayley on $\Z_{r+1}$. In any abelian quotient representation, two distinct involutions would generate a group of order at most four. Thus the quotient directions are a noninvolutive element and its negative, and they generate the quotient. The $r$ occupied quotient vertices induce the original path. Starting at one endpoint, each successive vertex must take the cycle step in the same direction, since stepping back would revisit a vertex. This gives the $r$ consecutive cosets in the statement.
\end{proof}

Figure~\ref{fig:cosets} shows the case $r=4$. For $r=3$, the completion at order $4q$ is $C_4[q]=K_{2q,2q}$, and $\eta(P_3[q])=4q$ by the host in $\Z_2\times\Z_{2q}$. The opposite base vertices are open twins, so the stabilizer has order $2q$.

\subsection{Multipartite hosts and a sharp square test}

\begin{theorem}[Multipartite equality and the square move]\label{thm:square}
Let $G=K_{a_1,\dots,a_\ell}$ with $\ell\ge2$ and $b=\max_ia_i$. In every abelian Cayley realization of order $\ell b$, the parts lie in distinct cosets of a subgroup $H$ of order $b$, each largest part fills its coset, and $S=A\setminus H$.

Fix an induced square $a,u,c,v,a$ in $G$, with $a,c$ in one part and $u,v$ in another. Both parts have size at least two. Impose in the root state the two opposite-edge equalities
\[
f(u)-f(a)=f(c)-f(v),\qquad f(c)-f(u)=f(v)-f(a),
\]
with the signs of \eqref{eq:state} chosen accordingly relative to the vertex order. This child admits a realization at order $\ell b$ if and only if $\ell$ is even.
\end{theorem}

\begin{proof}
Let $D$ be the image of a largest part and choose one representative $c_i$ from each part image. The translates $c_i+D$ are disjoint because a difference of representatives in distinct parts is an edge difference, whereas $D-D$ is disjoint from $S$. This gives the lower bound $|A|\ge\ell b$, attained by placing the parts in distinct cosets in $\Z_\ell\times\Z_b$.

If equality holds, replacing $c_i$ by any $c_i'$ from the same part leaves the other translates fixed. The replacement translate fills exactly the same remaining set, so $c_i'-c_i\in H=\Stab_A(D)$. Applying this to the largest part shows that $D$ is a full coset of $H$, whence $|H|=b$. Each other part is contained in a coset of $H$, and the cosets are distinct by disjointness of the translates. Differences within $D$ fill $H$, and differences from a representative of each other part to all of $D$ fill every nonzero $H$-coset. These differences force $S=A\setminus H$.

Both opposite-edge equalities rearrange to the same label identity, $f(a)+f(c)=f(u)+f(v)$. Modulo $H$, the difference of the two part cosets is a nonzero involution. This requires $\ell$ even. If $\ell$ is even, use $\Z_\ell\times\Z_b$ and put the two part cosets above $0$ and $\ell/2$, respectively. Assign $a,c$ fibre coordinates $0,1$ and give $u,v$ the same fibre coordinates $0,1$, respectively. Both opposite-edge equalities hold since $\ell/2$ is its own negative. Fill each part with distinct coordinates in its assigned coset. This is a realization at order $\ell b$.
\end{proof}

The order $\ell b$ is known~\cite{FB-hosts}. The equality structure supplies the square verdict and fixes the degree $(\ell-1)b$ in every minimum host. The even case concerns a single specified move from the root. Additional signed relations can exclude that order.

\section{Signed states at a rigid host order}\label{sec:states}

\subsection{Equations in a fixed abelian extension}
The quotient in Theorem~\ref{thm:rigidity} determines which pairs of fibres are adjacent. The signed equations can be transferred to the fibre group even when the ambient extension is nonsplit.

\begin{proposition}[Fibre equations over a fixed quotient representation]\label{prop:fibreeq}
Use the setting of Theorem~\ref{thm:rigidity} with $Y$ open-twin-free. Fix an abelian Cayley representation of $Y$ with labelling $\gamma\colon V(Y)\to B$ and connection set $T_B$. Fix an abelian group $A$ and a surjection $\pi\colon A\to B$ with kernel $H$ of order $q$, and choose a set section $s\colon B\to A$. For an edge $e=(u,v)$ of $X[q]$, let $x_u,x_v$ be the corresponding vertices of $X$. The state is realizable in the prescribed fibre cosets exactly when the following conditions hold.
\begin{enumerate}
\item[(i)] For each class $c$, the signed differences $\sigma_e(\gamma(x_v)-\gamma(x_u))$, over all edges of class $c$, have a common value $b_c\in B$. If $c$ is declared involutive then $2b_c=0$.
\item[(ii)] There exist $h_v,\delta_c\in H$ with the $h_v$ distinct in each fibre, satisfying
\begin{equation}\label{eq:fibreeq}
\begin{aligned}
h_v-h_u-\sigma_e\delta_{c(e)}&=\sigma_es(b_{c(e)})-s(\gamma(x_v))+s(\gamma(x_u)),\\
2\delta_c&=-2s(b_c)\qquad(c\in I).
\end{aligned}
\end{equation}
\end{enumerate}
In particular the right sides in \eqref{eq:fibreeq} lie in $H$.
\end{proposition}

\begin{proof}
Projection of \eqref{eq:state} gives (i). Write the vertex labels as $s(\gamma(x_v))+h_v$ and the gains as $s(b_c)+\delta_c$. Substituting into \eqref{eq:state} gives (ii). Conversely, choose the labels and gains from such a solution and take $S=\pi^{-1}(T_B)$. The quotient supplies all joins and all nonjoins between fibres, and the distinct fibre coordinates ensure injectivity. Since $0\notin T_B$, each fibre is independent. The equations verify the prescribed signed state. If $2b_c=0$, then $2s(b_c)\in H$, as required for a declared involution.
\end{proof}

The affine terms are relevant in general. On a path, all quotient edge differences equal a consistently oriented step up to sign, and the chosen lifts can be made successive multiples of one element. This yields the stronger split-host criterion below.

\subsection{The signed-state problem at the minimum order}
For a vertex $v$, let $i(v)$ be its fibre index. If $e=(u,v)$ is an oriented edge, write $j_e=i(v)-i(u)\in\{1,-1\}$. Fix a signed state $P$. We say its quotient directions agree if for each class $c$ there is a sign $\epsilon_c$ with
\begin{equation}\label{eq:directions}
\sigma_ej_e=\epsilon_{c(e)}\qquad (e\in E(G)).
\end{equation}

\begin{theorem}[Split-host criterion]\label{thm:split}
Let $r\ge4$ and $q\ge2$. A signed state on $P_r[q]$ has a realization at order $T=(r+1)q$ if and only if it has no declared involution class, \eqref{eq:directions} holds, and there is a finite abelian group $H$ of order $q$ with elements $h_v,\delta_c\in H$ satisfying
\begin{equation}\label{eq:split}
h_v-h_u=\sigma_e\delta_{c(e)}\quad (e=(u,v)),\qquad h_a\ne h_b\quad (a\ne b,\ i(a)=i(b)).
\end{equation}
For any such solution, the labels $(i(v),h_v)$ in $\Z_{r+1}\times H$ give an induced realization with connection set $\{1,-1\}\times H$.
\end{theorem}

\begin{proof}
In a realization at order $T$, apply Corollary~\ref{cor:pathhosts} and express the labels as $is+h_v$, with $h_v\in H$. Each edge gain projects to one of the two cycle directions. A declared involution is impossible since its gain would project to an element of order $r+1$. Consistency of the projected class gains is precisely \eqref{eq:directions}. Write $g_c=\epsilon_cs+\delta_c$. Substitution in \eqref{eq:state} cancels the terms in $s$, since $j_e=\sigma_e\epsilon_{c(e)}$ as integers. This gives \eqref{eq:split}. Within a fibre, injectivity of $f$ is injectivity of the $h_v$.

Conversely, let the displayed conditions hold and take the proposed split labels. They are distinct. Among the residues $0,\dots,r-1$, two indices differ by $1$ or $-1$ modulo $r+1$ exactly when they are consecutive in the path. Indeed, the only nonconsecutive pair whose difference could wrap around is $\{0,r-1\}$, and $r-1\equiv-2\not\equiv\pm1\pmod{r+1}$ because $r+1\ge5$. Thus the given connection set makes the labelling induced. For each class use the gain $(\epsilon_c,\delta_c)$. Equations \eqref{eq:directions} and \eqref{eq:split} give \eqref{eq:state}.
\end{proof}

The criterion covers nonsplit ambient groups as well. Their possible fibre groups are included on the right side, and the existence of a solution can always be witnessed in the split group. If $q$ is prime, $H\cong\Z_q$ and the equations are linear over $\F_q$, with the indicated injectivity constraints. For composite $q$, testing a single fibre group gives a sufficient positive test, while a complete negative test must cover every abelian type of order $q$.

\begin{proposition}[Single signed merges at the root]\label{prop:singlemerge}
Let $r\ge4$ and $q\ge2$, and orient every edge of $P_r[q]$ towards the next fibre. A single relation equating the gain on one edge to $\tau\in\{1,-1\}$ times the gain on a different edge preserves order $(r+1)q$ exactly when $\tau=1$ and the two arrows have distinct tails and distinct heads. For $M=(r-1)q^2$, the number of preserving signed merges is
\[
\binom{M}{2}-2(r-1)q\binom{q}{2}.
\]
\end{proposition}

\begin{proof}
Each forward gain projects to the same generator of $\Z_{r+1}$, so the quotient forces $\tau=1$. Equal gains at a shared tail force equal head labels, and equal gains at a shared head force equal tail labels. Both violate injectivity.

For sufficiency, use the split host of Theorem~\ref{thm:split}. If the arrows are disjoint, give the endpoints of the first arrow fibre coordinate zero and the endpoints of the second a fixed nonzero coordinate. This assigns distinct coordinates wherever the two arrows meet the same fibre and gives both arrows zero fibre difference. If the arrows meet with the head of one equal to the tail of the other, their three vertices lie in three different fibres. Give each coordinate zero. In both cases complete the coordinates bijectively in each fibre. Finally, for each of the $r-1$ joins there are $q\binom{q}{2}$ pairs with a shared tail and equally many with a shared head. The two counts are disjoint.
\end{proof}

\begin{corollary}[Binary fibre decision]\label{cor:binary}
The target-order decision problem in Theorem~\ref{thm:split} for $q=2$ reduces to a single affine linear system over $\F_2$ after checking the projected directions and declared involutions. With $n$ vertices, $\kappa$ signed classes and $M=|E(G)|+r$, ordinary elimination uses $O(M(n+\kappa)\min\{M,n+\kappa\})$ field operations.
\end{corollary}

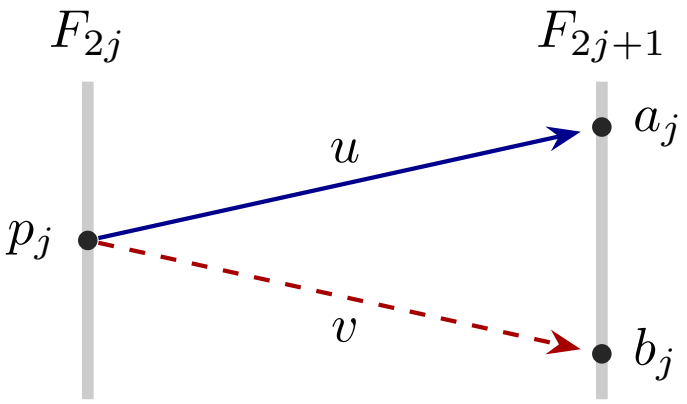
\begin{figure}[t]
\centering
\begin{tikzpicture}[x=1cm,y=1cm,dot/.style={circle,fill=black!85,inner sep=1.3pt}]
\draw[line width=2.2pt,black!20] (0,-1.05)--(0,1.05);
\draw[line width=2.2pt,black!20] (3.4,-1.05)--(3.4,1.05);
\node[font=\small] at (0,1.35) {$F_{2j}$};
\node[font=\small] at (3.4,1.35) {$F_{2j+1}$};
\node[dot,label=left:{\small$p_j$}] (p) at (0,0) {};
\node[dot,label=right:{\small$a_j$}] (a) at (3.4,0.75) {};
\node[dot,label=right:{\small$b_j$}] (b) at (3.4,-0.75) {};
\draw[-{Stealth[length=2.2mm]},thick,blue!55!black,shorten >=2pt] (p) -- node[above,font=\small,black]{$u$} (a);
\draw[-{Stealth[length=2.2mm]},thick,red!65!black,dashed,shorten >=2pt] (p) -- node[below,font=\small,black]{$v$} (b);
\end{tikzpicture}
\caption{The two marked arrows for one input edge $uv$. Their common tail forces the two class gains to have different fibre coordinates. Unmarked vertices and arrows are omitted.}
\label{fig:gadget}
\end{figure}

\begin{proof}
The only abelian fibre group of order two is $\F_2$. In a fibre $\{a,b\}$, distinctness is the equation $h_a+h_b=1$. Append the $r$ such rows to the edge equations in \eqref{eq:split}. There are $n+\kappa$ variables and $|E(G)|+r$ rows. The split construction recovers a witness from any solution.
\end{proof}

\subsection{Complexity at the minimum order}
For a fixed fibre group $H$, \eqref{eq:split} is a finite-domain constraint satisfaction problem with ternary gain equations and pairwise disequalities. Equations alone over finite abelian groups admit polynomial-time solution~\cite{GoldmannRussell}. More generally, constraints of bounded arity that are cosets of subgroups of powers of a fixed finite group can be solved in polynomial time~\cite{FederVardi}. The disequality $h_a\ne h_b$ is such a constraint only when $q=2$, where it is the coset $h_a+h_b=1$ used in Corollary~\ref{cor:binary}. For $q\ge3$ the relation $\{(x,y)\in H^2: x\ne y\}$ has $q(q-1)$ elements, which does not divide $|H^2|=q^2$, so it is not a coset of a subgroup of $H^2$. Here the injectivity constraints require simultaneous nonvanishing. Schaefer's affine case~\cite{Schaefer} accounts for the binary algorithm, and the general finite-domain dichotomy was proved independently by Bulatov and Zhuk~\cite{Bulatov,Zhuk}. The structural criterion gives the exact reduction to these constraints. For fixed composite $q$, the decision is a disjunction over the finitely many abelian group types of order $q$. The reduction below proves hardness for the restricted incidence patterns arising from path blow-ups.

The input lists the vertices and edges, the signed class of each edge oriented by vertex order, and the declared involution classes. The ordered partition into $r$ fibres of size $q$ may be supplied and checked. Without it, group vertices by equal open neighbourhoods and check that the quotient is a path and each join is complete. For $r\ge4$ these classes are exactly the fibres. Either choice gives a polynomial-time encoding and recognition of the graph family.

\begin{theorem}[Complexity classification]\label{thm:complexity}
Fix $q\ge2$. Given an explicit signed state on $P_r[q]$ with $r\ge4$, deciding whether the state has a realization in an abelian host of order $(r+1)q$ is in P if $q=2$ and is NP-complete if $q\ge3$. The hardness holds for states obtained from the root by positive merges with all edges oriented forward and no declared involutions. Such an instance may also include a larger-host witness that survives every merge.
\end{theorem}

\begin{proof}
For $q=2$, apply Corollary~\ref{cor:binary}. For membership in NP, specify a cyclic-factor presentation of a fibre group of total order $q$ and the coordinates $h_v,\delta_c$ from Theorem~\ref{thm:split}. Check the order of the product, the quotient directions, the absence of involution declarations, the edge equations, and distinctness in each fibre. These checks are polynomial in the size of the explicit input.

For fixed $q\ge3$, reduce from $q$-colourability. The case $q=3$ is NP-complete~\cite{GareyJohnsonStockmeyer}. For $q>3$, adjoining a $(q-3)$-clique adjacent to every original vertex reduces $3$-colourability to $q$-colourability. Let $K$ be the input graph, with $m_K=|E(K)|$ edges indexed $j=0,\dots,m_K-1$, and set $r=\max(4,2m_K)$. For the edge $uv$ at index $j$, choose $p_j\in F_{2j}$ and distinct $a_j,b_j\in F_{2j+1}$. Put the arrows $p_j\to a_j$ and $p_j\to b_j$ in classes named $u$ and $v$, respectively (Figure~\ref{fig:gadget}). Arrows named by the same vertex of $K$ form a single class. Every other arrow has its own class. All signs are positive and the directions agree. The explicit output has $rq$ vertices and $(r-1)q^2$ edges, hence size polynomial in the input size.

Suppose the state is realizable at the target order. By Theorem~\ref{thm:split} the arrows give $h_{a_j}=h_{p_j}+\delta_u$ and $h_{b_j}=h_{p_j}+\delta_v$. Since $a_j,b_j$ share a fibre, their labels are distinct, and hence $\delta_u\ne\delta_v$. Identifying the $q$ elements of $H$ with colours gives a proper colouring of the nonisolated vertices. Isolated vertices can receive any colour.

Conversely, identify the colours with the elements of $\Z_q$. In each marked pair of fibres put $h_{p_j}=0$, $h_{a_j}=\delta_u$, and $h_{b_j}=\delta_v$. Each fibre occurs in at most one marked pair. The assigned coordinates within it are distinct and can be extended to a bijection with $\Z_q$. Assign to each singleton arrow its actual fibre difference. Thus \eqref{eq:split} holds, and the split construction realizes the state. This argument uses only the $q$ elements and cancellation in the fibre group, including at composite $q$.

Finally, put $h=\max(q+1,|V(K)|)$. Assign distinct elements of $\Z_h$ to all vertices of $K$, and repeat the fibre construction with injections into $\Z_h$. The group $\Z_{r+1}\times\Z_h$, with connection set $\{1,-1\}\times\Z_h$, gives a larger-host witness of polynomial size. It satisfies every intended equality, so it survives any sequence of positive merges giving the constructed classes.
\end{proof}

The reduction is direct once Theorem~\ref{thm:split} is available, and its interest lies in the restrictions under which hardness persists. Two arrows of one constructed class have their tails in distinct fibres and their heads in distinct fibres, so each merge, applied alone to the root, preserves order $(r+1)q$ by Proposition~\ref{prop:singlemerge}. Hardness therefore comes only from the combination of individually admissible merges, and knowing a realization of the state at a larger order does not make the minimum-order question easier. The construction keeps $q$ fixed and uses at most $|V(K)|$ nonsingleton classes; Section~\ref{sec:conclusion} records the cases of a bounded number of such classes and of $q$ in the input.

\subsection{Order-specific obstructions}

\begin{proposition}[Projection of an integer identity]\label{prop:projection}
Suppose $\sum_va_vf(v)=0$ is forced by a signed state and the integer coefficients sum to zero. For equality in Theorem~\ref{thm:rigidity} with open-twin-free $Y$, the quotient labelling $\gamma$ satisfies $\sum_va_v\gamma(x_v)=0$. In the equality case of Theorem~\ref{thm:square}, the corresponding sum of part cosets vanishes in $A/H$. For $P_r[q]$ the condition is
\[
\sum_va_vi(v)\equiv0\pmod{r+1}.
\]
\end{proposition}

\begin{proof}
Apply the quotient homomorphism $A\to A/H$ to the original identity. The zero sum of coefficients makes the identity independent of translating the labels. Corollary~\ref{cor:pathhosts} gives the path formula after identifying the quotient generator with $1$.
\end{proof}

In particular, let $a,c$ be distinct vertices of $F_i$ and let $b,d$ be distinct vertices of $F_j$, with $i\ne j$. The single identity $f(a)+f(c)=f(b)+f(d)$ can hold at order $(r+1)q$ exactly when $2(j-i)\equiv0\pmod{r+1}$. For sufficiency use a split host, assigning the same two distinct fibre coordinates to each marked pair, and complete the labels in each fibre. Additional constraints on a state can still prevent a realization.

\begin{corollary}[Square and fibre collision certificates]\label{cor:square}
A state on $P_r[q]$ is excluded at order $T$ in either of the following cases.
\begin{enumerate}
\item[(i)] The state implies $f(a)+f(c)=f(b)+f(d)$ for distinct $a,c\in F_i$ and distinct $b,d\in F_{i+1}$.
\item[(ii)] The state implies $m(f(b)-f(a))=0$ for distinct $a,b$ in one fibre and an integer $m\ge1$ with $\gcd(m,q)=1$.
\end{enumerate}
For (ii), the lattice certificate is $m(p_b-p_a)=\lambda M_P$ with $\lambda$ integral. In particular, $m=2$ is allowed when $q$ is odd.
\end{corollary}

\begin{proof}
For (i), the quotient equation would give $2(s+H)=0$, contradicting $\operatorname{ord}(s+H)=r+1$. In (ii), the difference is in a group $H$ of order $q$. Multiplication by $m$ is invertible on $H$ since its exponent divides $q$. Therefore $f(a)=f(b)$, contradicting injectivity.
\end{proof}

For (ii), let $u$ be the image of $p_b-p_a$ in $U_P$. If $u$ has infinite order, no multiplier certificate of this form exists. If it has finite order $t$, the annihilating multipliers are exactly the multiples of $t$. Thus checking $\gcd(t,q)=1$ detects every coprime multiplier certificate of this form for the pair. A certified exclusion at order $T$ can still allow a realization at a larger order.

\begin{example}[A valid move that loses the minimum]\label{ex:validmove}
Start from the root state of $P_r[q]$ and choose a square $a,b,c,d,a$ with $a,c$ in one fibre and $b,d$ in the next. Equating the differences along the directed edges $a\to b$ and $d\to c$, and along $b\to c$ and $a\to d$, forces the diagonal relation in Corollary~\ref{cor:square}. The state nevertheless has a realization in $\F_3^{rq-2}$. Give $a,b,c,d$ the labels $0,x,x+y,y$, with $x,y$ distinct basis vectors, and give each remaining vertex its own other basis vector.

Among the square vertices, the edge differences are $\pm x,\pm y$ and the nonedge differences have support two in $x,y$. For a pair involving a remaining vertex, the outside basis coordinates and their signs identify which outside vertices occur and on which side of the difference they occur. If there is just one outside vertex in the pair, the remaining coordinates identify the other endpoint. Thus no edge difference is a nonedge difference. The two directed equalities hold, so the child is realizable, but its least order is greater than $T$.
\end{example}

\begin{theorem}[Torsion capacity of a fibre]\label{thm:torsion}
In every realization at the target order, suppose the labels of a fixed nonempty vertex set $B_0$ lie in a coset of a subgroup $H$ of order $q$. Suppose further that the signed relations force $m(f(b)-f(a))=0$ for each pair $ab$ in a spanning tree on $B_0$, for a common positive integer $m$. Every realization at this order then satisfies
\begin{equation}\label{eq:torsion}
|B_0|\le|H[m]|=\prod_{j=1}^t\gcd(s_j,m)\le\prod_{p\mid m}p^{\nu_p(q)},\qquad H[m]=\{h\in H: mh=0\},
\end{equation}
where $H\cong\prod_{j=1}^t\Z_{s_j}$. The last bound holds over every abelian type of order $q$. The pairs in the implication tree need not be edges of the input graph.
\end{theorem}

\begin{proof}
Fix an anchor $a\in B_0$. Summing the identities along the paths of the tree shows that every label difference from $a$ belongs to $H[m]$. Injectivity bounds the number of labels by the size of that subgroup. On a cyclic factor $\Z_{s_j}$ the kernel of multiplication by $m$ has size $\gcd(s_j,m)$. Its prime divisors divide $m$, and its $p$-part is at most the $p$-part of $H$. This proves \eqref{eq:torsion}.
\end{proof}

If $\gcd(m,q)=1$, the capacity is one and the theorem specializes to the pairwise collision rule. For composite $q$ with a common prime divisor of $m$ and $q$, several individually possible pair constraints can together force exclusion.

\begin{example}[A fibre obstruction beyond the coprime pair rule]\label{ex:fibre}
Consider $P_4[6]$. In the fibre at position zero mark three vertices $x,a,b$, and in the next fibre mark four vertices $y_1,z_1,y_2,z_2$. Write $u\to v$ for the directed edge difference $f(v)-f(u)$. Equate the gain of $x\to y_1$ with that of $a\to z_1$ and the gain of $x\to z_1$ with that of $a\to y_1$. Use the analogous two equalities with $b,y_2,z_2$. These four identifications imply
\[
2(f(a)-f(x))=2(f(b)-f(x))=0.
\]
At order $30$, Theorem~\ref{thm:torsion} bounds the three labels by the size of the $2$-torsion in an order-six fibre group, which is two. Therefore the child has no realization at order $30$.

The child does have a realization in $\Z_5\times\F_2^3$, of order $40$. In each fibre use first coordinate equal to the path position and choose six distinct second coordinates. With $e_1,e_2,e_3$ the coordinate unit vectors, use $0,e_1,e_2$ for $x,a,b$, and $0,e_1,e_3,e_3+e_2$ for $y_1,z_1,y_2,z_2$, respectively. Fill the other positions by distinct second coordinates in their fibre. With connection set $\{1,-1\}\times\F_2^3$, the labelling is induced and the four gain equalities hold. Every difference of distinct labels within any fibre is now a nonzero element of order two. Thus no odd multiplier can annihilate such a difference in every realization of the state. The coprime pair rule at $q=6$ therefore cannot certify this exclusion.
\end{example}

\subsection{Subgroup capacity and fibre divisibility}
Throughout this subsection, fix a signed state $P$ and a target order $T$. Assume that in every realization at order $T$, the images of the specified nonempty sets $B_1,\dots,B_s$ each lie in a coset of a common subgroup $H$ of order $q$. The coset may depend on the set. For path blow-ups at $T=(r+1)q$, the fibres satisfy this hypothesis by Corollary~\ref{cor:pathhosts}. Write $\bar p_v$ for the image of $p_v$ in $U_P$ and put
\[
W(B)=\langle\bar p_b-\bar p_a: a,b\in B\rangle\le U_P.
\]

For a finitely generated abelian group $W$, let $c_{p,j}(W)$ be its free rank plus the number of cyclic factors in its $p$-primary torsion subgroup of order at least $p^j$. The following formula uses the classical subgroup and quotient types of finite abelian $p$-groups~\cite{Butler,Macdonald}.

\begin{proposition}[Largest image and subgroup capacity]\label{prop:capacity}
For a finitely generated abelian group $W$ and a finite abelian group $H$, let
\[
C(W,H)=\max_{\varphi\colon W\to H}|\varphi(W)|,
\]
where the maximum is over homomorphisms. Then
\begin{equation}\label{eq:capacity}
C(W,H)=\prod_{p\mid|H|}p^{\sum_{j\ge1}\min(c_{p,j}(W),\,c_{p,j}(H))}.
\end{equation}
If $B$ is one of the sets confined to a coset of $H$ at order $T$, then $|B|\le C(W(B),H)$. The maximum of $C(W,H)$ over all abelian groups of order $q$ is $\gcd(q,|W|)$ when $W$ is finite and $q$ when $W$ is infinite.
\end{proposition}

\begin{proof}
For a finite abelian $p$-group $K$, the two descriptions
\[
c_{p,j}(K)=\dim_{\F_p}(p^{j-1}K/p^jK)=\dim_{\F_p}((p^{j-1}K)[p])
\]
give monotonicity under quotients and under subgroups, respectively. Let $p^e$ be the exponent of the $p$-part $H_p$. The $p$-part of any image is a quotient of the $p$-part of $W/p^eW$ and a subgroup of $H_p$. For $j\le e$, the former group has $c_{p,j}$ equal to $c_{p,j}(W)$. This gives the upper bound in \eqref{eq:capacity}.

List the cyclic exponents $a_i$ of the $p$-part of $W/p^eW$ and $b_i$ of $H_p$ in decreasing order, padding with zeros. For each $i$, map onto the cyclic group of order $p^{\min(a_i,b_i)}$ and embed it in the $i$-th factor of $H_p$. The number of resulting exponents at least $j$ is $\min(c_{p,j}(W),c_{p,j}(H))$. Combining the maps for all primes attains the bound.

A realization maps $W(B)$ to $H$, and the distinct labels of $B$ lie in a single translate of its image. This proves the bound on $|B|$. For finite $W$, any image has order dividing both $q$ and $|W|$. Each finite abelian $p$-group has quotients of every $p$-power order up to its own order, by reducing the exponents of its cyclic factors. Thus $W$ has a quotient of order $\gcd(q,|W|)$, which embeds as a direct factor in some abelian group of order $q$. If $W$ is infinite, a free generator can map to a generator of $\Z_q$.
\end{proof}

\begin{proposition}[Equivalence with the multiplier test over all fibre types]\label{prop:equiv}
Let $B$ be confined to one coset at order $T$, with $|B|\le q$. Allow both capacity tests to use any subset of $B$. The all-types bound of Proposition~\ref{prop:capacity} gives an exclusion exactly when the lattice-certified multiplier test of Theorem~\ref{thm:torsion} gives one. For prime-power $q$, these exclusions are exactly those of the coprime pair rule on $B$.
\end{proposition}

\begin{proof}
If a spanning tree of a subset supplies lattice certificates for one multiplier $m$, the tree differences generate its group $W$, and $mW=0$. Thus $W$ is finite with prime divisors among those of $m$, and $\gcd(q,|W|)\le\prod_{p\mid m}p^{\nu_p(q)}$. An all-types multiplier exclusion is also a subgroup-capacity exclusion on that subset.

Conversely, let $D\subseteq B$ violate the subgroup bound, and write $W=W(D)$. Then $W$ is finite since $|D|\le q$. Put $\mathcal P=\{p\mid q: \nu_p(|W|)<\nu_p(q)\}$, and let $W_{\mathcal P}$ be the sum of the corresponding primary components of $W$. Partition $D$ by the projections of its anchored differences to $W_{\mathcal P}$. There are at most $|W_{\mathcal P}|$ classes. The largest class $D_1$ therefore satisfies
\[
|D_1|\ge\frac{|D|}{|W_{\mathcal P}|}>\frac{\gcd(q,|W|)}{|W_{\mathcal P}|}=\prod_{\substack{p\mid q\\ p\notin\mathcal P}}p^{\nu_p(q)}.
\]
The differences within $D_1$ lie in the complementary sum of primary components. The exponent $m$ of that sum annihilates them in $U_P$, which supplies the integer lattice memberships for any spanning tree on $D_1$: since $U_P=\Z^\kappa/\Lambda_P$, the identity $m(\bar p_b-\bar p_a)=0$ means $m(p_b-p_a)\in\Lambda_P$ for all $a,b\in D_1$, so these certificates hold in the integer lattice, as Theorem~\ref{thm:torsion} requires, and not merely in $U_P$. No prime in $\mathcal P$ divides $m$, so the displayed bound implies $|D_1|>\prod_{p\mid m}p^{\nu_p(q)}$. The multiplier test excludes $D_1$.

If $q=p^\nu$, a multiplier exclusion on a subset of at most $q$ vertices requires $p\nmid m$, since otherwise the bound is $q$. An excluded subset then has at least two vertices, and any pair in it gives a coprime certificate. Conversely, a coprime pair already violates the multiplier bound on that pair.
\end{proof}

On a prescribed marked set the subgroup bound can be smaller than the multiplier bound, as Example~\ref{ex:capacity} shows.

\begin{theorem}[Fibre separation and a divisibility certificate]\label{thm:divisibility}
Put $\Wall=\sum_{i=1}^sW(B_i)$. A realization at order $T$ induces a homomorphism $\Wall\to H$ under which, for each $i$, the anchored elements $\bar p_b-\bar p_{a_i}$ for $b\in B_i$ have pairwise distinct images, where $a_i\in B_i$. In particular, for distinct $a,b\in B_i$, the condition
\begin{equation}\label{eq:divisibility}
\bar p_b-\bar p_a\in q\Wall
\end{equation}
excludes order $T$. For a prescribed type $H$, $q$ can be replaced by the exponent of $H$.
\end{theorem}

\begin{proof}
All generators of $\Wall$ map into $H$, and the images of the anchored elements are distinct by injectivity on the vertices of each set. The order $q$ annihilates $H$, as does its exponent. Thus \eqref{eq:divisibility} forces $f(a)=f(b)$.
\end{proof}

\begin{figure}[t]
\centering
\begin{tikzpicture}[x=1cm,y=1cm,
  dot/.style={circle,fill=black!85,inner sep=1.3pt},
  cl/.style={circle,draw,solid,fill=white,inner sep=0.6pt,font=\scriptsize}]
\foreach \x/\l in {0/F_0,3.2/F_1,6.4/F_2,9.6/F_3}{\draw[line width=2.2pt,black!20] (\x,-1.15)--(\x,1.15); \node[font=\small] at (\x,1.75) {$\l$};}
\node[dot,label=above:{\small$a$}] (a) at (0,0.9) {};
\node[dot,label=below:{\small$b$}] (b) at (0,-0.9) {};
\node[dot,label=above:{\small$c$}] (c) at (3.2,0.9) {};
\node[dot,label=below:{\small$d$}] (d) at (3.2,-0.9) {};
\node[dot,label=above:{\small$g$}] (g) at (6.4,0.9) {};
\node[dot,label=right:{\small$e$}] (e) at (6.4,0) {};
\node[dot,label=below:{\small$h$}] (h) at (6.4,-0.9) {};
\node[dot,label=right:{\small$z$}] (z) at (9.6,0) {};
\tikzset{ar/.style={-{Stealth[length=2.2mm]},thick,shorten >=2pt,shorten <=1pt}}
\draw[ar,blue!55!black] (a)--node[cl,pos=.5]{1}(c);
\draw[ar,blue!55!black] (c)--node[cl,pos=.42]{1}(e);
\draw[ar,red!65!black] (b)--node[cl,pos=.5]{2}(d);
\draw[ar,red!65!black] (d)--node[cl,pos=.42]{2}(e);
\draw[ar,blue!55!black,dashed] (c)--node[cl,pos=.62]{3}(g);
\draw[ar,blue!55!black,dashed] (g)--node[cl,pos=.5]{3}(z);
\draw[ar,red!65!black,dashed] (d)--node[cl,pos=.62]{4}(h);
\draw[ar,red!65!black,dashed] (h)--node[cl,pos=.5]{4}(z);
\end{tikzpicture}
\caption{The four nonsingleton gain classes in Example~\ref{ex:divisibility}. Each class consists of two arrows with equal gains, marked by the class number. Classes~1 and~2 (solid) end at $e$, classes~3 and~4 (dashed) end at $z$; blue arrows leave $a$, $c$ or $g$, red arrows leave $b$, $d$ or $h$.}
\label{fig:classes}
\end{figure}
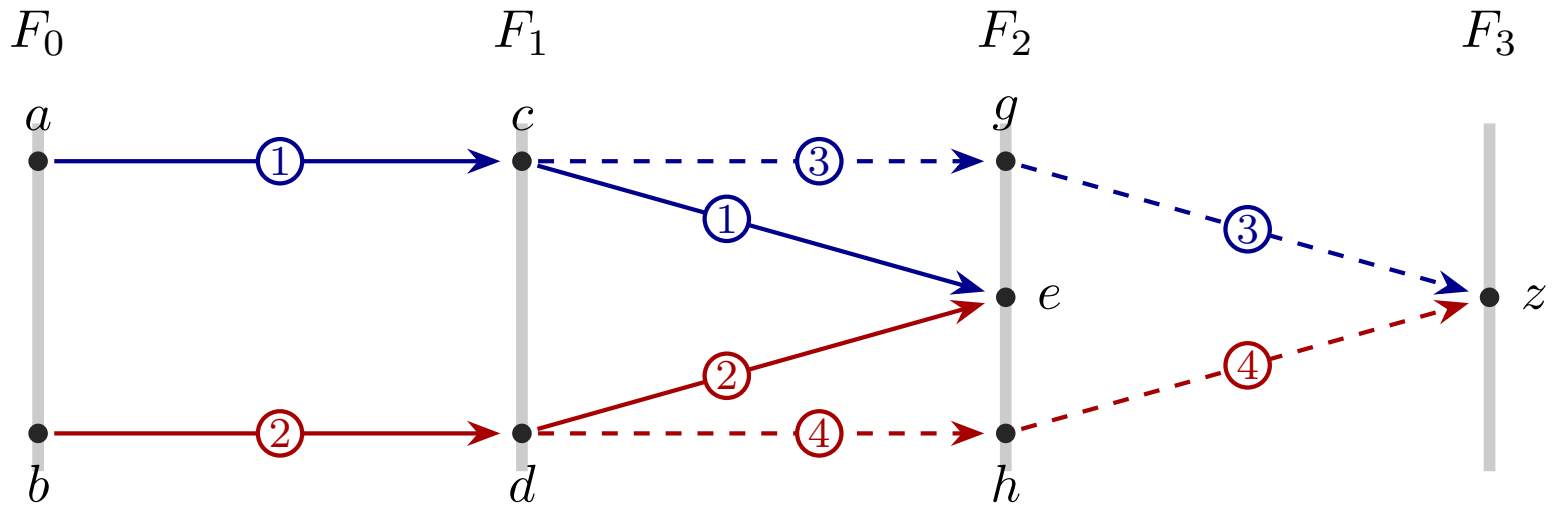

Condition \eqref{eq:divisibility} detects exactly those single differences that vanish under every map from $\Wall$ to $\Z_q$, by the cyclic-factor argument of Lemma~\ref{lem:forced}. Lemma~\ref{lem:pair} shows when this test is also exact in the full presentation. Simultaneous separation still requires one map to separate all pairs.

Let $W'\le\Z^\kappa$ be generated by the integer differences $p_y-p_x$ for pairs within the specified sets. A certificate for \eqref{eq:divisibility} is
\[
p_b-p_a=q\sum_jc_j(p_{y_j}-p_{x_j})+\lambda M_P,\qquad c_j\in\Z,
\]
where $\lambda$ is integral and each pair $x_j,y_j$ lies in one set $B_i$. One Hermite normal form of $\Lambda_P+qW'$ supports all such pair tests. The coprime pair test is a special case. If $mw=0$ in $U_P$ for $w=\bar p_b-\bar p_a$ and $\gcd(m,q)=1$, B\'ezout's identity gives $w=qxw$ for some integer $x$.

\begin{example}[A divisibility exclusion beyond capacity]\label{ex:divisibility}
On $P_4[4]$, take $a,b\in F_0$, $c,d\in F_1$, $e,g,h\in F_2$, and $z\in F_3$. Orient edges from $F_i$ to $F_{i+1}$. Give the edges in each of
\[
\{ac,ce\},\qquad\{bd,de\},\qquad\{cg,gz\},\qquad\{dh,hz\}
\]
a common gain, leaving the other edges in singleton classes. Figure~\ref{fig:classes} shows the four classes. The first two equations equate $2f(c)-f(a)$ and $2f(d)-f(b)$ to $f(e)$. The last two equate $2f(g)-f(c)$ and $2f(h)-f(d)$ to $f(z)$. In $U_P$ this gives
\[
\bar p_b-\bar p_a=2(\bar p_d-\bar p_c)=4(\bar p_h-\bar p_g).
\]
Theorem~\ref{thm:divisibility} excludes order $20$.

To see that the state can be realized, order the vertices of the four fibres with the marked vertices first, in the order just displayed. Use first coordinate $i$ on $F_i$ and the following integer second coordinates in these orders.
\[
\begin{array}{c|rrrr}
F_0&1&5&0&2\\
F_1&0&2&1&3\\
F_2&-1&0&1&2\\
F_3&0&1&2&3
\end{array}
\]
The gain equalities hold over the integers in the second coordinate. Reducing modulo $M=8$ or $20$ preserves distinctness in each fibre. The resulting labels in $\Z_5\times\Z_M$, with connection set $\{1,-1\}\times\Z_M$, induce $P_4[4]$. This gives hosts of orders $40$ and $100$.

The integer second coordinates give a homomorphism $U_P\to\Z$ that is nonzero on every within-fibre difference. Thus every such difference has infinite order, and no subset of a fibre is excluded by either capacity test or the coprime pair rule. The order-$100$ host has exponent $20$, so a forced-forbidden-vector certificate with modulus $20$ would contradict Lemma~\ref{lem:forced}. An exhaustive search over the split hosts of order $20$, for both fibre types $\Z_4$ and $\Z_2^2$, confirms the exclusion; it is included in the ancillary files.
\end{example}

For prime-power $q$, the divisibility test subsumes both all-types capacity tests by Proposition~\ref{prop:equiv}. For general $q$, the tests can detect different obstructions. Example~\ref{ex:capacity} gives the reverse separation at $q=12$.

\begin{example}[Capacity on a prescribed set]\label{ex:capacity}
In the first two fibres of $P_4[12]$, mark $B=\{x_0,x_1,x_2,u_1,u_2,z_1,z_2\}$ in $F_0$ and $y_0,y_1,y_2,v_0,v_1,v_2,Y_1,Y_2,w_1,w_2$ in $F_1$. Define $u_0=x_0$. Use six classes of forward arrows, with $j$ taken modulo $3$ in the first four:
\[
\begin{gathered}
\{x_jy_j\}_j,\quad\{x_jy_{j+1}\}_j,\quad\{u_jv_j\}_j,\quad\{u_jv_{j+1}\}_j,\\
\{x_0Y_1,z_1Y_2,x_1w_1,z_2w_2\},\quad\{x_0Y_2,z_1Y_1,x_1w_2,z_2w_1\}.
\end{gathered}
\]
All unlisted arrows are singletons. Use vertex differences in $U_P$. Subtracting the gains of the first two classes shows that the $y_j$ form an arithmetic progression of period $3$, and the $x_j$ have its common difference $x_1-x_0$. The third and fourth classes give the corresponding statement for the $u_j$. The two final classes give $2(z_1-x_0)=0$ and $z_2-x_1=z_1-x_0$. Thus $W(B)$ is generated by $x_1-x_0$, $u_1-x_0$, $z_1-x_0$, of orders dividing $3,3,2$, respectively.

For a larger host, take $\Z_5\times H'$ with $H'=\Z_3\times\Z_6$, and use the path positions as first coordinates. In the displayed orders of the marked vertices, use the following fibre coordinates:
\[
\begin{aligned}
F_0&: (0,0),(1,0),(2,0),(0,2),(0,4),(0,3),(1,3),\\
F_1&: (0,0),(1,0),(2,0),(0,1),(0,3),(0,5),(1,1),(1,4),(2,1),(2,4).
\end{aligned}
\]
They are distinct within each fibre and give constant gains in the six classes. Completing each fibre by distinct coordinates, with connection set $\{1,-1\}\times H'$, gives an induced realization of order $90$. The three differences generating $W(B)$ map to independent generators of orders $3,3,2$. Hence $W(B)\cong\Z_3^2\oplus\Z_2$.

At order $60$, Proposition~\ref{prop:capacity} bounds the seven labels by $\gcd(12,18)=6$. On all of $B$, every common multiplier is divisible by $6$, so the multiplier bound over all fibre types is $12$. The smaller set $\{x_0,x_1,x_2,u_1,u_2\}$ admits multiplier $3$ and has capacity at most $3$ by Theorem~\ref{thm:torsion}. This demonstrates the role of the subset choice in Proposition~\ref{prop:equiv}. The order-$90$ realization sends every within-fibre difference into $H'$, whose exponent divides $12$, and separates all such pairs. It therefore also shows that the divisibility test \eqref{eq:divisibility} cannot exclude this example.
\end{example}

\begin{lemma}[Exact single-pair collision on a path blow-up]\label{lem:pair}
Suppose the directions of a signed state on $P_r[q]$ agree and there are no declared involutions. Take the $B_i$ to be all the fibres. Then $U_P/\Wall$ is free abelian. For $a,b$ in one fibre and every integer $m\ge1$,
\[
\bar p_b-\bar p_a\in m\Wall\iff p_b-p_a\in\Lambda_P+m\Z^\kappa.
\]
For a fixed abelian fibre group $H$, taking $m$ to be its exponent detects exactly the pairs that collide under every homomorphism $U_P\to H$. Taking $m=q$ detects exactly the pairs that collide under all homomorphisms to all abelian groups of order $q$.
\end{lemma}

\begin{proof}
Use the vertex presentation $U_P=X/L_P$ from Section~\ref{sec:vertexpres}, with $x_{v_0}=0$ for $v_0\in F_0$. Let $W\le X$ be the lattice generated by all within-fibre differences. After quotienting by $W$, each fibre has one vertex coordinate $y_i$, with $y_0=0$. A basis of $X/W$ is $b_i=y_{i+1}-y_i$, $0\le i<r-1$. If $e$ joins $F_j$ to $F_{j+1}$, its signed edge row $\sigma_e(x_v-x_u)$ projects to $\epsilon_{c(e)}b_j$ by \eqref{eq:directions}. Thus each class relation projects to $\pm(b_j-b_\ell)$, and there are no other types of relation. Form a graph on the basis indices with an edge for each such identification. The quotient identifies all basis elements in each connected component and is freely generated by one element per component. This proves that $U_P/\Wall\cong X/(W+L_P)$ is free abelian.

If $w\in\Wall\cap mU_P$, write $w=mu$. The image of $u$ in $U_P/\Wall$ is killed by $m$, so $u\in\Wall$. Hence $\Wall\cap mU_P=m\Wall$. In gain coordinates, membership in $mU_P$ is membership in $\Lambda_P+m\Z^\kappa$ before quotienting. Lemma~\ref{lem:forced} proves the fixed-type claim. For the all-types claim, every group of order $q$ is killed by $q$, and the cyclic group of order $q$ detects any pair outside $qU_P$.
\end{proof}

\subsection{A smaller search space for prime fibres}\label{sec:prime}

\begin{theorem}[Prime-fibre difference forms]\label{thm:prime}
Let $q$ be prime, suppose the directions agree, and assume no declared involutions. On the solution space $L$ of the edge equations in \eqref{eq:split} over $\F_q$, take the forms $\ell_{ab}=h_b-h_a$ for distinct $a,b$ in each fibre. A realization exists at order $(r+1)q$ exactly when all the forms are nonzero at some point of $L$. A zero form gives an exclusion. Otherwise, if the forms span a space of dimension $\dlin$, one can decide existence by testing at most $(q-1)^{\dlin-1}$ candidate images after elimination. When $q=3$, one may instead add $\sum_{v\in F_i}h_v=0$ for every fibre and take one difference form per fibre on the resulting solution space.
\end{theorem}

\begin{proof}
Theorem~\ref{thm:split} gives the simultaneous nonvanishing criterion. Choose a basis of $\dlin$ forms from the list. The evaluation map $L\to\F_q^{\dlin}$ on this basis is surjective. Each coordinate of an admissible image is nonzero, and scaling all the coordinates preserves admissibility. The first coordinate may therefore be fixed to $1$, giving $(q-1)^{\dlin-1}$ candidates. Evaluate the remaining forms using their expansions in the basis. A passing image lifts to a point of $L$ and gives a split witness.

For $q=3$, distinct fibre coordinates are a permutation of $0,1,2$ and sum to zero. If three elements sum to zero and two are equal, all three are equal. Thus on the subspace defined by the fibre sums, one nonzero difference per fibre gives exactly the injectivity condition, and the same search applies with the rank of these forms.
\end{proof}

Elimination and checking each image take polynomial time. This gives fixed-parameter tractability in $\dlin$ for fixed prime $q$. It is a nowhere-zero point problem for a linear map, related to the simultaneous nonvanishing question of Alon and Tarsi~\cite{AlonTarsi}. Group connectivity~\cite{JaegerEtAl} also imposes nonvanishing over finite abelian groups, on edge flows with a prescribed boundary. If at most $q$ distinct kernels occur and none of the forms vanishes identically, a witness exists. If $\dim L=D$, the union of these kernels has size at most $1+q(q^{D-1}-1)<q^D$. See Khare~\cite{Khare} for subspace coverings.

\subsection{Rank-parameter search for arbitrary fibre size}
For a direction-consistent state without declared involutions, put
\[
K_q=\Wall/q\Wall,\qquad D_q=\{\bar p_b-\bar p_a+q\Wall: a\ne b,\ i(a)=i(b)\}\subseteq K_q.
\]
Write $d_q$ for the minimum number of generators of $K_q$, and $a(q)$ for the number of abelian group types of order $q$.

\begin{theorem}[Finite difference-group search]\label{thm:dq}
Under the hypotheses of Theorem~\ref{thm:split}, first test direction consistency and the absence of declared involutions. If both tests pass, realization at order $(r+1)q$ is equivalent to the existence of an abelian group $H$ of order $q$ and a homomorphism $\psi\colon K_q\to H$ with $\psi(z)\ne0$ for all $z\in D_q$. For each abelian type $H$, at most $q^{d_q}$ assignments to generators need to be tested. Including all types, the running time is $a(q)q^{d_q}$ times a polynomial in the explicit input size. In particular, the decision is fixed-parameter tractable in $d_q$ for each fixed $q$, and in the pair $(q,d_q)$ when $q$ varies.
\end{theorem}

\begin{proof}
A solution of the edge equations in \eqref{eq:split} is a homomorphism $U_P\to H$: send the signed gain generators to the $\delta_c$ and use $h_v$ equal to the image of $p_v$, after translating the root coordinate to zero. This follows from the spanning-tree presentation in Section~\ref{sec:signed}. The remaining inequalities ask that the within-fibre differences have nonzero images. Restrict such a homomorphism to $\Wall$. Since $qH=0$, the restriction factors through $K_q$.

Conversely, Lemma~\ref{lem:pair} gives a free abelian quotient $U_P/\Wall$. Lifting a basis of that quotient yields a splitting of $U_P$ as $\Wall$ plus a free abelian complement. A homomorphism from $K_q$ therefore lifts to $\Wall$ and extends to $U_P$, for example by sending the complement to zero. The image of each marked difference is nonzero, so Theorem~\ref{thm:split} gives a split host.

For the algorithm, let $L_q=\Lambda_P+q\Z^\kappa$, and let $L_q'$ be $L_q$ with all within-fibre difference rows adjoined. The intersection identity in Lemma~\ref{lem:pair} identifies $K_q$ with $L_q'/L_q$, carrying the indicated markings. Compute Hermite bases of the two full-rank lattices. In the basis of $L_q'$, compute the Smith form of the inclusion of $L_q$, retaining the coordinate transformations for the marked rows. These are polynomial-time integer operations~\cite{KannanBachem}. If the nontrivial invariant factors are $s_1,\dots,s_{d_q}$, a candidate is a list $h_1,\dots,h_{d_q}\in H$ with $s_jh_j=0$ for every $j$. Each marked row can then be evaluated in these coordinates. There are at most $q^{d_q}$ lists. All fibre types can be obtained from the partitions of the prime-power exponents of $q$. Factoring by trial division is polynomial here because the explicitly listed graph has at least $q$ vertices. This proves the running-time bound.
\end{proof}

When $q$ is prime, $K_q$ is a vector space, and the span of the difference forms in Theorem~\ref{thm:prime} is its image in the dual of the solution space. The splitting above makes this map injective. Hence, for prime $q$,
\[
d_q=\dlin,
\]
where $\dlin$ is the dimension in Theorem~\ref{thm:prime}, and the normalization in Theorem~\ref{thm:prime} replaces the $q^{d_q}$ candidates of Theorem~\ref{thm:dq} by $(q-1)^{d_q-1}$.

\begin{example}[Two fibre types of order four]\label{ex:twotypes}
In $P_4[4]$, take distinct vertices $a,c,d\in F_1$, vertices $u,v\in F_0$ and vertices $w,x\in F_2$, all distinct within their respective fibres. Orient edges forward and make each displayed pair a class with positive signs:
\[
(u\to a,\ v\to c),\qquad(v\to a,\ u\to c),\qquad(a\to w,\ d\to x),\qquad(a\to x,\ d\to w).
\]
Leave every other edge in its own class. The first two equations force $h_c-h_a$ to be killed by two, and the last two do the same for $h_d-h_a$. By injectivity they are distinct nonzero elements. Thus $\Z_4$ cannot serve as the fibre group. In $H=\Z_2^2$ with basis $e_1,e_2$, assign $h_a=0$, $h_c=e_1$, $h_d=e_2$, and put $(h_u,h_v)=(0,e_1)$, $(h_w,h_x)=(0,e_2)$. These values satisfy all four equalities and extend to bijections in the fibres. This gives a minimum-order witness in $\Z_5\times\Z_2^2$.
\end{example}

\section{Pair certificates in ternary fibres}\label{sec:experiment}

In this sampling model, we started from singleton forward-edge classes and sampled two classes uniformly per proposal. We accepted a merge when its arrows had distinct tails and distinct heads. We used the Mersenne Twister generator of the Python standard library (\texttt{random.Random}), restarted with seed $8$ for each row of Table~\ref{tab:sample}, and repeated the whole experiment with seed $9$. Proposals were capped at $5{,}000$ per sample, and all samples reached the prescribed merge count. The ancillary script fixes the remaining implementation details. We decided realizability by enumerating the ternary solution space with one vertex coordinate fixed to zero. A pair certificate is a within-fibre difference that vanishes on the solution space of the edge equations before adding fibre-sum constraints. By Lemma~\ref{lem:pair} this is the modulo-three lattice test for a forced collision.

\begin{table}[htb]
\centering\small
\setlength{\tabcolsep}{3.5pt}
\begin{tabular}{lrrrrrrcc}
\toprule
& & & \multicolumn{2}{c}{Exclusions} & \multicolumn{2}{c}{Without pair cert.} & \multicolumn{2}{c}{Share without (95\% CI)}\\
\cmidrule(lr){4-5}\cmidrule(lr){6-7}\cmidrule(lr){8-9}
Graph & Merges & Samples & seed 8 & seed 9 & seed 8 & seed 9 & seed 8 & seed 9\\
\midrule
$P_4[3]$ & 4 & 400 & 137 & 105 & 94 & 78 & 68.6\% (60.4--75.8) & 74.3\% (65.2--81.7)\\
$P_4[3]$ & 7 & 400 & 369 & 363 & 155 & 158 & 42.0\% (37.1--47.1) & 43.5\% (38.5--48.7)\\
$P_4[3]$ & 10 & 400 & 398 & 397 & 3 & 3 & 0.8\% (0.3--2.2) & 0.8\% (0.3--2.2)\\
$P_5[3]$ & 8 & 300 & 266 & 267 & 189 & 185 & 71.1\% (65.3--76.2) & 69.3\% (63.5--74.5)\\
$P_5[3]$ & 12 & 300 & 299 & 300 & 8 & 9 & 2.7\% (1.4--5.2) & 3.0\% (1.6--5.6)\\
\bottomrule
\end{tabular}
\caption{Exact minimum-order decisions for sampled ternary-fibre states, for two seeds of the generator. The columns headed ``Without pair cert.''\ count exclusions on which no individual pair is forced to collide. The last two columns give that count as a share of the exclusions, with a Wilson score interval computed from the counts; it reflects sampling variation within the model only.}
\label{tab:sample}
\end{table}

Table~\ref{tab:sample} shows the dependence on the merge count and the sampling rule. For example, after four merges on $P_4[3]$ with seed $8$, $94$ of the $137$ exclusions have no single-pair certificate. As the merge count grows, almost every sampled state is excluded and almost every exclusion has a pair certificate: after ten merges on $P_4[3]$, $3$ of the $398$ exclusions lack one. For the first three such states in that sample, a separate search in $\Z_{15}$ exhausted all injective labellings normalized at one vertex, checking gains and induced adjacency directly. Since $\Z_{15}$ is the only abelian type at order $15$, these checks confirm the three exclusions independently of the split criterion. With seed $9$, every share lies inside the corresponding seed-$8$ interval. The number of exclusions after four merges on $P_4[3]$ changes more, from $137$ to $105$ of $400$ samples.

\section{Conclusion}\label{sec:conclusion}

Equality in the cut bound determines the whole regular completion of a blow-up of a vertex-deleted regular graph. For an open-twin-free completed base, the fibres of an abelian Cayley completion are full subgroup cosets. On a path blow-up this structure determines exactly which signed states can attain the minimum order. The projected directions must agree, the state must have no declared involutions, and one abelian group of order $q$ must satisfy the gain equations and separate the vertices in each fibre.

The binary case reduces to linear elimination. For every fixed $q\ge3$, the constraints on a path blow-up encode $q$-colourability, even with a larger-host witness supplied. The difference subgroup determines both the exact test for a forced pair collision and the parameter of a search that works for composite as well as prime fibre sizes. The ternary sample shows why exact single-pair tests can still leave joint infeasibility undetected.

For a procedure that lowers the degree of a minimum host by merging gains, these results separate what can be certified cheaply, namely single merges (Proposition~\ref{prop:singlemerge}) and forced pair collisions (Lemma~\ref{lem:pair}), from what cannot be decided efficiently in general unless P${}={}$NP (Theorem~\ref{thm:complexity}). Theorem~\ref{thm:dq} gives an exact procedure whose cost is governed by $d_q$.

\noindent\emph{Scope and limitations.} The rigidity theorem requires a regular base and equality in the Erd\H{o}s--Kelly bound. The signed-state criterion is proved for path blow-ups with $r\ge4$; for other bases Proposition~\ref{prop:fibreeq} only gives the fibre equations, and the case $r=3$, where the base $C_4$ has open twins, is not covered. The hardness result is for fixed $q$, and all results concern the minimum order. Table~\ref{tab:sample} covers two graphs, ternary fibres and two generator seeds, and measures the sampling model rather than any search procedure.

\noindent\emph{Open questions.} What is the complexity of deciding $\eta(G)\le N$ when no signed state is supplied? Does Theorem~\ref{thm:rigidity} extend to nonregular bases, or describe the minimum hosts when the base has open twins? Does the signed-state problem remain NP-complete when the number of nonsingleton classes is bounded, and what is its complexity when $q$ is part of the input? Which signed-state families admit a pair certificate for every exclusion beyond the covering criterion of Section~\ref{sec:prime}?

\section*{Data availability}
The ancillary files of the arXiv version contain four scripts and a README. The script \texttt{table1\_sampling.py} reproduces Table~\ref{tab:sample} for both seeds, and \texttt{z15\_cases.py} repeats the three direct order-$15$ confirmations of Section~\ref{sec:experiment}. The script \texttt{check\_examples.py}, with the exhaustive search \texttt{direct\_search.c}, checks the minimum orders of $P_4[2]$ and $P_4[3]$, Proposition~\ref{prop:singlemerge} on $P_4[2]$, $P_4[3]$ and $P_5[2]$, Theorem~\ref{thm:square} on five complete multipartite graphs, and Examples~\ref{ex:validmove}, \ref{ex:fibre}, \ref{ex:divisibility}, \ref{ex:capacity} and~\ref{ex:twotypes}. Each stated realization is verified directly, and each exclusion is checked in every abelian group of the relevant order, except in Example~\ref{ex:fibre}, where the exclusion is checked through the split criterion of Theorem~\ref{thm:split}. A larger archive of inputs and checking scripts from an earlier version of this work has Zenodo DOI \href{https://doi.org/10.5281/zenodo.24858930}{10.5281/zenodo.24858930}.

\section*{AI disclosure}
The authors used ChatGPT (OpenAI, GPT-6.2 Sol) to assist with editing. ChatGPT also independently replayed the ternary sampling experiment. The authors used Claude (Anthropic, Opus 5.5) to assist with revising the exposition and the discussion of related work. Claude generated the ternary sampling data of Table~\ref{tab:sample}, including the second seed, wrote the ancillary scripts, and ran search experiments for an earlier version of this work that are not reported here. The authors take responsibility for the proofs, computations, references and the full content of the article.

\end{document}